\documentclass[12pt,fleqn]{article}

\usepackage{amsmath,amssymb,amsthm}
\usepackage{geometry} 
\usepackage[pdfpagemode=UseNone,pdfstartview=FitH,hypertexnames=false]{hyperref}

\newcommand{\A}{{\mathcal A}}
\newcommand{\dist}[2]{\text{dist}\, (#1,#2)}
\newcommand{\eps}{\varepsilon}
\newcommand{\F}{{\mathcal F}}
\newcommand{\M}{{\mathcal M}}
\newcommand{\N}{\mathbb N}
\newcommand{\Ne}{{\mathcal N}}
\newcommand{\norm}[2][]{\left\|#2\right\|_{#1}}
\newcommand{\Pz}{{\mathcal P}}
\newcommand{\PSP}[1]{$(\text{PSP})_{#1}$}
\newcommand{\R}{\mathbb R}
\newcommand{\RP}{\R \text{P}}
\newcommand{\seq}[1]{\left(#1\right)}
\newcommand{\set}[1]{\left\{#1\right\}}
\newcommand{\bgset}[1]{\big\{#1\big\}}
\newcommand{\tPhi}{\widetilde{\Phi}}
\newcommand{\tPsi}{\widetilde{\Psi}}
\newcommand{\Z}{\mathbb Z}

\newenvironment{enumroman}{\begin{enumerate}

}{\end{enumerate}}

\newtheorem{corollary}{Corollary}[section]
\newtheorem{lemma}[corollary]{Lemma}
\newtheorem{proposition}[corollary]{Proposition}
\newtheorem{theorem}[corollary]{Theorem}

\theoremstyle{definition}
\newtheorem{definition}[corollary]{Definition}

\theoremstyle{remark}
\newtheorem{remark}[corollary]{Remark}

\numberwithin{equation}{section}

\title{\bf Scaled eigenvalue problems without Poho\v{z}aev identity assumptions}
\author{\bf Kanishka Perera\\
Department of Mathematics\\
Florida Institute of Technology\\
150 W University Blvd, Melbourne, FL 32901-6975, USA\\
\em kperera@fit.edu}
\date{}

\begin{document}

\maketitle

\begin{abstract}
In the theory of scaled eigenvalue problems developed by Mercuri and Perera, it was assumed that every eigenfunction satisfies a Poho\v{z}aev type identity. In the applications this identity has to be verified separately for each problem, and the verification typically requires regularity results that are not always available. We show that this assumption can be removed. More specifically, we show that, under the remaining assumptions of that theory, every scaled eigenvalue problem admits an unbounded sequence of minimax eigenvalues defined using the $\Z_2$-cohomological index with the property that every eigenvalue from this sequence has at least one associated eigenfunction that satisfies the Poho\v{z}aev type identity. This identifies the minimax values with eigenvalues, and the index estimates for the sublevel and superlevel sets that are needed to construct linking sets and estimate critical groups continue to hold. The proof replaces the constrained variational formulation with a free functional whose augmented functional detects the identity, and uses a deformation lemma of Ikoma together with a piercing argument along the fibers of the scaling.
\end{abstract}

\section{Introduction}

A scaling-based critical point theory was developed by Mercuri and Perera \cite{MR5043800}. Its starting point is the scaled eigenvalue problem
\begin{equation} \label{1.1}
A_s(u) = \lambda\, B_s(u) \quad \text{in } W^*,
\end{equation}
where $A_s$ and $B_s$ are scaled operators on a reflexive Banach space $W$ and $W^*$ is the dual of $W$. An unbounded sequence of eigenvalues of \eqref{1.1} was constructed in \cite{MR5043800} using the $\Z_2$-cohomological index of Fadell and Rabinowitz \cite{MR0478189}, and these eigenvalues were used to obtain linking sets, nontrivial critical groups, and existence and multiplicity results for perturbed problems. The construction is based on the assumption that every solution of \eqref{1.1} satisfies an identity that, in the applications, follows from a Poho\v{z}aev type identity (see $(H_{12})$ below). This identity is not a consequence of the equation in the abstract setting, and it has to be verified by hand for each problem. The verification amounts to testing the equation with the generator of the scaling, which is not an admissible test function in general, and therefore requires regularity and decay properties of weak solutions. For some operators, for example mixed fractional $p$-Laplacian operators, such properties are only known in a restricted range of the parameters (see \cite{PeSp3}). The purpose of this paper is to show that the assumption $(H_{12})$ is not needed in order to construct the eigenvalues, and that each of them has at least one eigenfunction that satisfies the identity in $(H_{12})$.

We recall the setting of \cite{MR5043800}. Let $W$ be an infinite dimensional reflexive Banach space. A scaling on $W$ is a continuous mapping $W \times [0,\infty) \to W,\, (u,t) \mapsto u_t$ satisfying
\begin{enumerate}
\item[$(H_1)$] $(u_{t_1})_{t_2} = u_{t_1 t_2}$ for all $u \in W$ and $t_1, t_2 \ge 0$,
\item[$(H_2)$] the mapping $W \to W,\, u \mapsto u_t$ is linear for all $t \ge 0$,
\item[$(H_3)$] $u_0 = 0$ and $u_1 = u$ for all $u \in W$,
\item[$(H_5)$] there exists $\varrho > 0$ such that $\norm{u_t} = \text{O}(t^\varrho)$ as $t \to \infty$, uniformly in $u$ on bounded sets.
\end{enumerate}
In \cite{MR5043800}, only the homogeneity $(\tau u)_t = \tau u_t$ for $\tau \in \R$ was assumed in $(H_2)$. The linearity assumed here is needed in the deformation lemma that we use, and it holds in all the applications of \cite{MR5043800}, where the scaling is of the form $u_t(x) = t^a\, u(tx)$. It was also assumed in \cite{MR5043800} that
\begin{enumerate}
\item[$(H_4)$] $u_t$ is bounded on bounded sets in $W \times [0,\infty)$.
\end{enumerate}
As noted in \cite{BhDaPe}, this is now a consequence of $(H_2)$ and the continuity of the scaling. Indeed, for each $t \ge 0$, the mapping $u \mapsto u_t$ is a bounded linear operator on $W$. For each $T > 0$ and $u \in W$, the set $\set{u_t : 0 \le t \le T}$ is compact and hence bounded, so
\[
\sup_{0 \le t \le T}\, \norm[\mathcal{L}(W)]{u \mapsto u_t} < \infty
\]
by the uniform boundedness principle, and $(H_4)$ follows. We have kept the numbering of \cite{MR5043800}, so $(H_4)$ does not appear in our list of assumptions.

Recall that $q \in C(W,W^*)$ is a potential operator if there is a functional $Q \in C^1(W,\R)$, called a potential for $q$, such that $Q' = q$. By replacing $Q$ with $Q - Q(0)$ if necessary, we may assume that $Q(0) = 0$. A scaled operator is an odd potential operator $q \in C(W,W^*)$ that maps bounded sets into bounded sets and satisfies
\[
q(u_t)\, v_t = t^s\, q(u)\, v \quad \forall u, v \in W,\, t \ge 0.
\]
Let $A_s$ and $B_s$ be scaled operators satisfying
\begin{enumerate}
\item[$(H_6)$] $A_s(u)\, u > 0$ for all $u \in W \setminus \set{0}$,
\item[$(H_7)$] every sequence $\seq{u_j}$ in $W$ such that $u_j \rightharpoonup u$ and $A_s(u_j)\, (u_j - u) \to 0$ converges strongly to $u$,
\item[$(H_8)$] $B_s(u)\, u > 0$ for all $u \in W \setminus \set{0}$,
\item[$(H_9)$] if $u_j \rightharpoonup u$ in $W$, then $B_s(u_j) \to B_s(u)$ in $W^*$.
\end{enumerate}
The potentials $I_s$ and $J_s$ of $A_s$ and $B_s$ with $I_s(0) = J_s(0) = 0$ are given by
\[
I_s(u) = \int_0^1 A_s(\tau u)\, u\, d\tau, \qquad J_s(u) = \int_0^1 B_s(\tau u)\, u\, d\tau,
\]
respectively. They are even, bounded on bounded sets, positive on $W \setminus \set{0}$, and satisfy
\begin{equation} \label{1.2}
I_s(u_t) = t^s\, I_s(u), \qquad J_s(u_t) = t^s\, J_s(u)
\end{equation}
for all $u \in W$ and $t \ge 0$ (see \cite[Proposition 2.2]{MR5043800}). It is assumed that
\begin{enumerate}
\item[$(H_{10})$] $I_s$ is coercive, i.e., $I_s(u) \to \infty$ as $\norm{u} \to \infty$,
\item[$(H_{11})$] the equation $I_s(tu) = 1$ has a unique positive solution $t$ for each $u \in W \setminus \set{0}$.
\end{enumerate}
We say that $\lambda \in \R$ is an eigenvalue of problem \eqref{1.1} if there is a $u \in W \setminus \set{0}$, called an eigenfunction associated with $\lambda$, satisfying \eqref{1.1}. Then $u_t$ is also an eigenfunction associated with $\lambda$ for all $t > 0$. The final assumption of \cite{MR5043800} is
\begin{enumerate}
\item[$(H_{12})$] every solution of equation \eqref{1.1} satisfies $I_s(u) = \lambda\, J_s(u)$.
\end{enumerate}
Let
\[
\M_s = \set{u \in W : I_s(u) = 1}, \qquad \Psi(u) = \frac{1}{J_s(u)}, \quad u \in W \setminus \set{0},
\]
and let $\tPsi = \Psi|_{\M_s}$. Then $\M_s$ is a complete, symmetric, and bounded $C^1$-Finsler manifold, and under $(H_{12})$, eigenvalues of problem \eqref{1.1} coincide with critical values of $\tPsi$ (see \cite[Proposition 2.5]{MR5043800}). Let $\F$ denote the class of symmetric subsets of $\M_s$, let $i(M)$ denote the cohomological index of $M \in \F$ (see Definition \ref{Definition 2.1}), and for $k \ge 1$, let
\[
\F_k = \set{M \in \F : i(M) \ge k}, \qquad \lambda_k := \inf_{M \in \F_k}\, \sup_{u \in M}\, \tPsi(u).
\]
It was shown in \cite[Theorem 2.10]{MR5043800} that if $(H_1)$--$(H_{12})$ hold, then $\lambda_k \nearrow \infty$ is a sequence of eigenvalues of problem \eqref{1.1}.

The role of $(H_{12})$ in this result is the following. If $u \in \M_s$ is a critical point of $\tPsi$, then the Lagrange multiplier rule gives
\[
A_s(u) = \lambda'\, B_s(u)
\]
for some $\lambda' > 0$, so $u$ is an eigenfunction. However, the eigenvalue $\lambda'$ is determined by the Lagrange multiplier and need not be equal to the critical value $\tPsi(u)$. When the scaling is the multiplication $u_t = tu$, testing the equation with $u$ gives $\lambda' = \tPsi(u)$. For a general scaling, the mapping $t \mapsto u_t$ is not differentiable, there is no admissible test function that plays the role of $u$, and $(H_{12})$ is what gives $\lambda' = I_s(u)/J_s(u) = \tPsi(u)$.

\begin{definition}
We say that $\lambda \in \R$ is a Poho\v{z}aev eigenvalue of problem \eqref{1.1} if there is a $u \in W \setminus \set{0}$, called a Poho\v{z}aev eigenfunction associated with $\lambda$, such that
\begin{equation} \label{1.3}
A_s(u) = \lambda\, B_s(u), \qquad I_s(u) = \lambda\, J_s(u).
\end{equation}
For $\lambda \in \R$, we denote by
\[
E_\lambda = \bgset{u \in \M_s : A_s(u) = \tPsi(u)\, B_s(u) \text{ and } \tPsi(u) = \lambda}
\]
the set of Poho\v{z}aev eigenfunctions associated with $\lambda$ that lie on $\M_s$.
\end{definition}

Every Poho\v{z}aev eigenvalue is an eigenvalue, and the two notions coincide when $(H_{12})$ holds. If $u$ satisfies \eqref{1.3}, then so does $u_t$ for all $t > 0$ by \eqref{1.2}, so every Poho\v{z}aev eigenvalue has a Poho\v{z}aev eigenfunction on $\M_s$. For $a \in \R$, let
\[
\tPsi^a = \bgset{u \in \M_s : \tPsi(u) \le a}, \qquad \tPsi_a = \bgset{u \in \M_s : \tPsi(u) \ge a}.
\]
Our main result is the following theorem.

\begin{theorem} \label{Theorem 1.2}
Assume $(H_1)$--$(H_3)$ and $(H_5)$--$(H_{11})$. Then $\lambda_k \nearrow \infty$ is a sequence of Poho\v{z}aev eigenvalues of problem \eqref{1.1}. Moreover,
\begin{enumroman}
\item \label{Theorem 1.2.i} the first eigenvalue is given by
\[
\lambda_1 = \min_{u \in \M_s}\, \tPsi(u) > 0,
\]
\item \label{Theorem 1.2.ii} the set $E_\lambda$ is compact for all $\lambda \in \R$, and if $\lambda_k = \dotsb = \lambda_{k+m-1} = \lambda$, then $i(E_\lambda) \ge m$,
\item \label{Theorem 1.2.iii} if $\lambda_k < \lambda < \lambda_{k+1}$, then
\[
i(\tPsi^{\lambda_k}) = i(\M_s \setminus \tPsi_\lambda) = i(\tPsi^\lambda) = i(\M_s \setminus \tPsi_{\lambda_{k+1}}) = k.
\]
\end{enumroman}
\end{theorem}

Thus, all the conclusions of \cite[Theorem 2.10]{MR5043800} hold without $(H_{12})$, with the additional information that the eigenvalues $\lambda_k$ have eigenfunctions satisfying the identity in $(H_{12})$. In particular, the pairs of sets $\tPsi^{\lambda_k}$ and $\tPsi_{\lambda_{k+1}}$, which are the building blocks of the scaled saddle point and linking geometries of \cite{MR5043800}, are available together with the index identities in \ref{Theorem 1.2.iii}. We note that, since the proof of the (PS) condition for $\tPsi$ in \cite[Proposition 2.6]{MR5043800} does not use $(H_{12})$, the values $\lambda_k$ are critical values of $\tPsi$ and the standard theory for $\tPsi$ applies to them even without $(H_{12})$. However, a critical point $u$ of $\tPsi$ at the level $\lambda_k$ only satisfies $A_s(u) = \lambda'\, B_s(u)$ for a Lagrange multiplier $\lambda'$ that need not be equal to $\lambda_k$. The main point of Theorem \ref{Theorem 1.2} is that $\lambda_k$ itself is an eigenvalue, with eigenfunctions that satisfy the identity in $(H_{12})$, and that the set $E_{\lambda_k}$ of such eigenfunctions on $\M_s$ has the index estimate in \ref{Theorem 1.2.ii}. We do not claim that every eigenfunction satisfies the identity in $(H_{12})$, and problem \eqref{1.1} may have eigenvalues that are not Poho\v{z}aev eigenvalues when $(H_{12})$ fails.

We now describe the idea of the proof. Critical points of $\tPsi$ are obtained from deformations of $\M_s$ that only use directions tangent to $\M_s$, and the direction of the scaling, which is transversal to $\M_s$, is not among them. To make this direction available, we use augmented functionals. This device goes back to Jeanjean \cite{MR1430506}, and deformation arguments for augmented functionals were developed by Hirata, Ikoma, and Tanaka \cite{MR2676816}, Hirata and Tanaka \cite{MR3943304}, and Ikoma \cite{MR4111984}, among others. Given $\Phi \in C^1(W,\R)$, the augmented functional is
\[
\tPhi(\theta,u) = \Phi(u_{e^\theta}), \quad (\theta,u) \in \R \times W,
\]
and when $\tPhi$ is of class $C^1$, its derivative in $\theta$ at $\theta = 0$ defines a functional $\Pz$ on $W$. The deformation lemma of Ikoma \cite{MR4111984} produces critical points $u$ of $\Phi$ that satisfy $\Pz(u) = 0$ in addition to $\Phi'(u) = 0$. We apply it to the free functional
\begin{equation} \label{1.4}
\Phi(u) = I_s(u) - \frac{1}{2}\, J_s(u)^2, \quad u \in W.
\end{equation}
By \eqref{1.2},
\[
\tPhi(\theta,u) = e^{s \theta}\, I_s(u) - \frac{1}{2}\, e^{2s \theta} J_s(u)^2,
\]
which is of class $C^1$ on $\R \times W$ even though the scaling is not differentiable, and
\[
\Phi'(u) = A_s(u) - J_s(u)\, B_s(u), \qquad \Pz(u) = s \left[I_s(u) - J_s(u)^2\right].
\]
So if $u \ne 0$, $\Phi'(u) = 0$, and $\Pz(u) = 0$, then \eqref{1.3} holds with $\lambda = J_s(u)$, i.e., $u$ is a Poho\v{z}aev eigenfunction, and its level is $\Phi(u) = \lambda^2/2$. On the other hand, the maximum of $\Phi$ on the fiber $\set{u_t : t \ge 0}$ through $u \in \M_s$ is $\tPsi(u)^2/2$. This allows us to transfer the minimax characterization of $\lambda_k$ on $\M_s$ to the levels $\lambda_k^2/2$ of $\Phi$. The transfer is not immediate since the deformations act on $W$ and do not preserve the set of fiber maxima. We carry it out by deforming a truncated cone over a sublevel set of $\tPsi$ and recovering a subset of $\M_s$ of the same index from the deformed cone by means of the piercing property of the cohomological index.

\begin{remark}
The identity $\Pz(u) = 0$ can also be built into a constrained formulation. On the set $\widetilde{\M}_s = \set{(\theta,u) \in \R \times W : e^{s \theta}\, I_s(u) = 1}$, consider the functional $(\theta,u) \mapsto e^{- s \theta}/J_s(u) = \tPsi(u_{e^\theta})$. A direct computation shows that $(\theta,u)$ is a critical point of this functional on $\widetilde{\M}_s$ if and only if $w = u_{e^\theta} \in \M_s$ satisfies $A_s(w) = \tPsi(w)\, B_s(w)$, i.e., if and only if $w \in E_\lambda$ with $\lambda = \tPsi(w)$. Since $\widetilde{\M}_s$ is the graph of $\theta = - (1/s) \ln I_s(u)$ over $W \setminus \set{0}$, this is the statement that the critical points of the scale invariant quotient $I_s(u)/J_s(u)$ on $W \setminus \set{0}$ are the Poho\v{z}aev eigenfunctions. A minimax theory for this quotient would require a deformation lemma on $\widetilde{\M}_s$. The free functional \eqref{1.4} has the advantage that the deformation lemma of \cite{MR4111984} applies to it as it stands.
\end{remark}

\section{Preliminaries}

By $(H_1)$ and $(H_3)$,
\begin{equation} \label{2.1}
(u_t)_{1/t} = u \quad \forall u \in W,\, t > 0,
\end{equation}
in particular, $u_t \ne 0$ for all $u \in W \setminus \set{0}$ and $t > 0$. First we recall the definition and some properties of the cohomological index.

\begin{definition}[Fadell and Rabinowitz \cite{MR0478189}] \label{Definition 2.1}
Let $\A$ denote the class of symmetric subsets of $W \setminus \set{0}$. For $A \in \A$, let $\overline{A} = A/\Z_2$ be the quotient space of $A$ with each $u$ and $-u$ identified, let $f : \overline{A} \to \RP^\infty$ be the classifying map of $\overline{A}$, and let $f^\ast : H^\ast(\RP^\infty) \to H^\ast(\overline{A})$ be the induced homomorphism of the Alexander-Spanier cohomology rings. The cohomological index of $A$ is defined by
\[
i(A) = \begin{cases}
0 & \text{if } A = \emptyset\\[5pt]
\sup \set{m \ge 1 : f^\ast(\omega^{m-1}) \ne 0} & \text{if } A \ne \emptyset,
\end{cases}
\]
where $\omega \in H^1(\RP^\infty)$ is the generator of the polynomial ring $H^\ast(\RP^\infty) = \Z_2[\omega]$.
\end{definition}

\begin{proposition}[Fadell and Rabinowitz \cite{MR0478189}] \label{Proposition 2.2}
The index $i : \A \to \N \cup \set{0,\infty}$ has the following properties.
\begin{enumerate}
\item[$(i_1)$] Definiteness. $i(A) = 0$ if and only if $A = \emptyset$.
\item[$(i_2)$] Monotonicity. If there is an odd continuous map from $A$ to $B$ (in particular, if $A \subset B$), then $i(A) \le i(B)$. Thus, equality holds when the map is an odd homeomorphism.
\item[$(i_4)$] Continuity. If $A$ is closed, then there is a closed neighborhood $N \in \A$ of $A$ such that $i(N) = i(A)$. When $A$ is compact, $N$ may be chosen to be a $\delta$-neighborhood $N_\delta(A) = \set{u \in W : \dist{u}{A} \le \delta}$.
\item[$(i_5)$] Subadditivity. If $A$ and $B$ are closed, then $i(A \cup B) \le i(A) + i(B)$.
\item[$(i_7)$] Piercing property. If $C$, $C_0$, and $C_1$ are closed and $\varphi : C \times [0,1] \to C_0 \cup C_1$ is a continuous map such that $\varphi(-u,t) = - \varphi(u,t)$ for all $(u,t) \in C \times [0,1]$, $\varphi(C \times [0,1])$ is closed, $\varphi(C \times \set{0}) \subset C_0$, and $\varphi(C \times \set{1}) \subset C_1$, then $i(\varphi(C \times [0,1]) \cap C_0 \cap C_1) \ge i(C)$.
\end{enumerate}
\end{proposition}

We have kept the numbering of \cite[Proposition 2.9]{MR5043800}. We will also use the fact that $i(A) < \infty$ if $A \in \A$ is compact. Indeed, $A$ can then be covered by finitely many sets of the form $D \cup (-D)$, where $D$ is a closed ball that does not contain the origin, each of these sets has index $1$ by $(i_2)$ since it has an odd continuous map into $\set{\pm 1}$, and the claim follows from $(i_2)$ and $(i_5)$.

Next we recall the deformation lemma for augmented functionals. For $\theta \in \R$, let $T_\theta\, u = u_{e^\theta}$. By $(H_1)$--$(H_3)$, $\seq{T_\theta}_{\theta \in \R}$ is a group of bounded linear operators on $W$, and the mapping $(\theta,u) \mapsto T_\theta\, u$ is continuous. Let $\Phi \in C^1(W,\R)$ be such that the augmented functional $\tPhi(\theta,u) = \Phi(T_\theta\, u)$ is of class $C^1$ on $\R \times W$, and let
\[
\Pz(u) = \frac{\partial \tPhi}{\partial \theta}\, (0,u), \quad u \in W.
\]
For $c \in \R$, we say that $\Phi$ satisfies the \PSP{c} condition if every sequence $\seq{u_j}$ in $W$ such that
\[
\Phi(u_j) \to c, \qquad \Phi'(u_j) \to 0, \qquad \Pz(u_j) \to 0
\]
has a convergent subsequence, and we set
\[
K_c = \set{u \in W : \Phi(u) = c,\, \Phi'(u) = 0,\, \Pz(u) = 0}, \qquad \Phi^a = \set{u \in W : \Phi(u) \le a}.
\]
The set $K_c$ is compact when $\Phi$ satisfies the \PSP{c} condition.

\begin{lemma}[{\cite[Lemma 2.5]{MR4111984}, \cite[Lemma 1.4]{BhDaPe}}] \label{Lemma 2.3}
Let $\Phi$ be even, let $c \in \R$, assume that $\Phi$ satisfies the {\em \PSP{c}} condition, and let $O$ be an open neighborhood of $K_c$, where $O = \emptyset$ is allowed if $K_c = \emptyset$. Then for every $\bar{\eps} > 0$, there exist $\eps \in (0,\bar{\eps})$ and an odd continuous map $h : W \to W$ such that
\begin{enumroman}
\item \label{Lemma 2.3.i} $h(u) = u$ if $|\Phi(u) - c| \ge \bar{\eps}$,
\item \label{Lemma 2.3.ii} $h(\Phi^{c + \eps} \setminus O) \subset \Phi^{c - \eps}$ and $h(\Phi^{c + \eps}) \subset \Phi^{c - \eps} \cup O$.
\end{enumroman}
\end{lemma}

Here $h = \eta(1,\cdot)$, where $\eta$ is the deformation of \cite[Lemma 2.5]{MR4111984}. Property \ref{Lemma 2.3.i} is not stated there, but it follows from the construction, in which $\eta$ is the projection to $W$ of the flow of a vector field on $\R \times W$ that vanishes outside the set $\bgset{|\tPhi - c| < \bar{\eps}}$ (see \cite[Lemma 1.4]{BhDaPe}). We note that $h$ is not a homeomorphism of $W$ in general.

\section{Proof of Theorem \ref{Theorem 1.2}}

Throughout this section we assume $(H_1)$--$(H_3)$ and $(H_5)$--$(H_{11})$, and $\Phi$ denotes the functional in \eqref{1.4}. For $u \in W \setminus \set{0}$, let
\[
t_u = \frac{1}{I_s(u)^{1/s}}, \qquad \pi(u) = u_{t_u}.
\]
Then $\pi : W \setminus \set{0} \to \M_s$ is an odd continuous map that restricts to the identity on $\M_s$, and $u = \pi(u)_{1/t_u}$ by \eqref{2.1}. Since $\M_s$ is bounded by $(H_{10})$ and $J_s$ is bounded on bounded sets,
\begin{equation} \label{3.1}
\lambda_1 = \inf_{u \in \M_s}\, \tPsi(u) > 0,
\end{equation}
where the first equality holds since $\F_1$ is the class of nonempty symmetric subsets of $\M_s$. We recall from \cite{MR5043800} that $\lambda_k < \infty$ for all $k \ge 1$, since the intersection of $\M_s$ with a $k$-dimensional subspace of $W$ is a compact set of index $k$ by $(H_{11})$. Clearly, $\lambda_k \le \lambda_{k+1}$. For later use we note that
\begin{equation} \label{3.2}
\lambda_k < a \implies i(\tPsi^a) \ge k, \qquad i(\tPsi^b) \ge k \implies \lambda_k \le b.
\end{equation}
The second implication is immediate from the definition of $\lambda_k$, and the first follows from $(i_2)$ since there is a $M \in \F_k$ with $\sup_M \tPsi < a$ and hence $M \subset \tPsi^a$. The sets $\tPsi^a$ are closed in $W$ since $\M_s$ is closed and $\Psi$ is continuous on $W \setminus \set{0}$.

\begin{lemma} \label{Lemma 3.1}
The functional $\Phi$ is even and of class $C^1$ with $\Phi(0) = 0$, its augmented functional $\tPhi$ is of class $C^1$ on $\R \times W$, and
\begin{equation} \label{3.3}
\Phi'(u) = A_s(u) - J_s(u)\, B_s(u), \qquad \Pz(u) = s \left[I_s(u) - J_s(u)^2\right]
\end{equation}
for $u \in W$. Moreover, $\Phi$ satisfies the {\em \PSP{c}} condition for all $c > 0$.
\end{lemma}

\begin{proof}
The first part follows from \eqref{1.4} and \eqref{1.2}, which gives $\tPhi(\theta,u) = e^{s \theta}\, I_s(u) - \frac{1}{2}\, e^{2s \theta} J_s(u)^2$. Let $c > 0$ and let $\seq{u_j}$ be a sequence in $W$ such that $\Phi(u_j) \to c$, $\Phi'(u_j) \to 0$, and $\Pz(u_j) \to 0$. By \eqref{1.4} and \eqref{3.3},
\[
\frac{1}{2}\, J_s(u_j)^2 = \Phi(u_j) - \frac{1}{s}\, \Pz(u_j) \to c, \qquad I_s(u_j) = \Phi(u_j) + \frac{1}{2}\, J_s(u_j)^2 \to 2c.
\]
So $\seq{u_j}$ is bounded by $(H_{10})$, and hence converges weakly to some $u \in W$ for a renamed subsequence since $W$ is reflexive. Then $B_s(u_j) \to B_s(u)$ in $W^*$ by $(H_9)$, and $J_s(u_j) \to \lambda := \sqrt{2c}$. So
\[
A_s(u_j) = \Phi'(u_j) + J_s(u_j)\, B_s(u_j) \to \lambda\, B_s(u) \quad \text{in } W^*
\]
by \eqref{3.3}. Since $u_j - u \rightharpoonup 0$, this implies that $A_s(u_j)\, (u_j - u) \to 0$, so $u_j \to u$ by $(H_7)$.
\end{proof}

Let
\[
\Ne = \set{u \in W \setminus \set{0} : I_s(u) = J_s(u)^2}.
\]
By \eqref{3.3}, $\Ne = \set{u \in W \setminus \set{0} : \Pz(u) = 0}$. The next lemma describes the behavior of $\Phi$ on the fibers of the scaling and relates the sets $K_c$ and $E_\lambda$.

\begin{lemma} \label{Lemma 3.2}
The following hold.
\begin{enumroman}
\item \label{Lemma 3.2.i} For $w \in \M_s$ and $t \ge 0$,
\begin{equation} \label{3.4}
\Phi(w_t) = t^s - \frac{t^{2s}}{2\, \tPsi(w)^2}, \qquad \frac{1}{s}\, \Pz(w_t) = t^s \left(1 - \frac{t^s}{\tPsi(w)^2}\right).
\end{equation}
In particular, $\Phi(w_t) \le \min\, \bgset{t^s,\tPsi(w)^2/2}$.
\item \label{Lemma 3.2.ii} The mapping $\nu : \M_s \to \Ne,\, w \mapsto w_{\tPsi(w)^{2/s}}$ is an odd homeomorphism with inverse $\pi|_\Ne$, and
\begin{equation} \label{3.5}
\Phi(z) = \frac{1}{2}\, \tPsi(\pi(z))^2 \quad \forall z \in \Ne.
\end{equation}
\item \label{Lemma 3.2.iii} For all $z \in W \setminus \set{0}$ with $I_s(z) < \lambda_1^2$, we have $\Pz(z) > 0$. In particular, $I_s(z) \ge \lambda_1^2$ for all $z \in \Ne$.
\item \label{Lemma 3.2.iv} For $\lambda > 0$ and $c = \lambda^2/2$, $K_c = \nu(E_\lambda) \subset \Ne$. In particular, $E_\lambda = \pi(K_c)$ is compact and $i(E_\lambda) = i(K_c)$.
\end{enumroman}
\end{lemma}

\begin{proof}
\ref{Lemma 3.2.i} Since $I_s(w) = 1$ and $J_s(w) = 1/\tPsi(w)$, \eqref{1.2} gives $I_s(w_t) = t^s$ and $J_s(w_t) = t^s/\tPsi(w)$, and \eqref{3.4} follows from \eqref{1.4} and \eqref{3.3}. The function $\tau \mapsto \tau - \tau^2/2\, \tPsi(w)^2$ is bounded by $\tau$ and has the maximum value $\tPsi(w)^2/2$ on $[0,\infty)$.

\ref{Lemma 3.2.ii} By \eqref{3.4}, for $w \in \M_s$ and $t > 0$, $w_t \in \Ne$ if and only if $t^s = \tPsi(w)^2$. So $\nu$ maps $\M_s$ into $\Ne$. It is continuous since the scaling and $\tPsi$ are continuous, it is odd by $(H_2)$ since $\tPsi$ is even, and $\pi(\nu(w)) = w$ for all $w \in \M_s$ since $\pi(w_t) = w$ for all $t > 0$ by \eqref{1.2} and \eqref{2.1}. If $z \in \Ne$, then $z = w_t$ with $w = \pi(z)$ and $t = 1/t_z$, so $t^s = \tPsi(w)^2$ and hence $z = \nu(\pi(z))$. Then \eqref{3.5} follows from \eqref{3.4} with $t^s = \tPsi(w)^2$.

\ref{Lemma 3.2.iii} Write $z = w_t$ with $w = \pi(z)$ and $t^s = I_s(z)$. Since $\tPsi(w) \ge \lambda_1$ by \eqref{3.1}, $t^s < \tPsi(w)^2$ and hence $\Pz(z) > 0$ by \eqref{3.4}.

\ref{Lemma 3.2.iv} Let $u \in K_c$. Then $u \ne 0$ since $\Phi(0) = 0 < c$, and $u \in \Ne$ since $\Pz(u) = 0$. By \eqref{3.3}, $A_s(u) = J_s(u)\, B_s(u)$ and $I_s(u) = J_s(u)^2$, so $c = \Phi(u) = J_s(u)^2/2$ and hence $J_s(u) = \lambda$. Let $w = \pi(u)$. Then $\tPsi(w) = \lambda$ by \eqref{3.5}, and $A_s(w) = \lambda\, B_s(w)$ since $w = u_{t_u}$ and $A_s$ and $B_s$ are scaled operators. So $w \in E_\lambda$ and $u = \nu(w)$. Conversely, if $w \in E_\lambda$ and $u = \nu(w) = w_t$ with $t^s = \lambda^2$, then $I_s(u) = \lambda^2$ and $J_s(u) = \lambda$ by \eqref{1.2}, and $A_s(u) = \lambda\, B_s(u) = J_s(u)\, B_s(u)$ as before. So $\Phi'(u) = 0$ and $\Pz(u) = 0$ by \eqref{3.3}, and $\Phi(u) = \lambda^2/2 = c$. The last assertion follows from \ref{Lemma 3.2.ii}, $(i_2)$, and the compactness of $K_c$, which holds by Lemma \ref{Lemma 3.1}.
\end{proof}

The following lemma is the main step of the proof. It transfers the deformation of Lemma \ref{Lemma 2.3} from $W$ to $\M_s$.

\begin{lemma} \label{Lemma 3.3}
Let $\lambda > 0$, let $c = \lambda^2/2$, and let $O$ be an open neighborhood of $K_c$ in $W$, where $O = \emptyset$ is allowed if $K_c = \emptyset$. Then there exist $\eps \in (0,c/2)$, a closed set $Q \in \A$, and an odd continuous map $\vartheta : Q \to \M_s$ such that, setting
\[
a = \sqrt{2\, (c + \eps)}, \qquad b = \sqrt{2\, (c - \eps)},
\]
we have $b < \lambda < a$ and
\begin{enumroman}
\item \label{Lemma 3.3.i} $i(Q) \ge i(\tPsi^a)$,
\item \label{Lemma 3.3.ii} $\vartheta(Q \setminus O) \subset \tPsi^b$,
\item \label{Lemma 3.3.iii} $\vartheta(Q) \subset \tPsi^b \cup \pi(O \setminus \set{0})$.
\end{enumroman}
\end{lemma}

\begin{proof}
By Lemma \ref{Lemma 3.1}, we can apply Lemma \ref{Lemma 2.3} with $\bar{\eps} = c/2$. Let $\eps \in (0,c/2)$ and $h$ be as in that lemma, and let $a$ and $b$ be as above. If $\tPsi^a = \emptyset$, we take $Q = \emptyset$, so suppose $\tPsi^a \ne \emptyset$. Then $a \ge \lambda_1$ by \eqref{3.1}. Fix $0 < t_0 < T$ such that
\begin{equation} \label{3.6}
t_0^s \le \min \set{c/2,\lambda_1^2}, \qquad T^s > 2a^2,
\end{equation}
and let
\[
X = \bgset{w_t : w \in \tPsi^a,\, t_0 \le t \le T}.
\]
The set $X$ is symmetric by $(H_2)$ and does not contain the origin. It is closed. Indeed, let $w_j \in \tPsi^a$ and $t_j \in [t_0,T]$ be such that $(w_j)_{t_j} \to z$. For a renamed subsequence, $t_j \to t \in [t_0,T]$. Then $w_j = ((w_j)_{t_j})_{1/t_j} \to z_{1/t}$ by \eqref{2.1} and the continuity of the scaling. Since $\tPsi^a$ is closed, $z_{1/t} \in \tPsi^a$, and $z = (z_{1/t})_t \in X$. Moreover,
\begin{equation} \label{3.7}
X \subset \Phi^{c + \eps}
\end{equation}
since $\Phi(w_t) \le \tPsi(w)^2/2 \le a^2/2 = c + \eps$ for $w \in \tPsi^a$ and $t \ge 0$ by Lemma \ref{Lemma 3.2} \ref{Lemma 3.2.i}.

Fix $\kappa \in (0,\lambda_1^2)$ and let
\[
g(z) = \max \set{\Pz(z)/s,\kappa - I_s(z)}, \quad z \in W.
\]
Then $g$ is continuous and even, and
\begin{equation} \label{3.8}
\set{z \in W : g(z) = 0} \subset \Ne.
\end{equation}
Indeed, let $g(z) = 0$. Then $z \ne 0$ since $g(0) = \kappa > 0$. If $I_s(z) < \lambda_1^2$, then $g(z) \ge \Pz(z)/s > 0$ by Lemma \ref{Lemma 3.2} \ref{Lemma 3.2.iii}, a contradiction. So $I_s(z) \ge \lambda_1^2 > \kappa$, and hence $\Pz(z) = 0$, i.e., $z \in \Ne$.

Now let
\[
C_0 = \set{u \in X : g(h(u)) \ge 0}, \qquad C_1 = \set{u \in X : g(h(u)) \le 0}.
\]
Since $h$ is odd and continuous and $g$ is even and continuous, $C_0$ and $C_1$ are closed sets in $\A$, and $C_0 \cup C_1 = X$. The map
\[
\varphi : \tPsi^a \times [0,1] \to X, \quad \varphi(w,t) = w_{(1 - t)\, t_0 + t\, T}
\]
is continuous, satisfies $\varphi(-w,t) = - \varphi(w,t)$ by $(H_2)$, and $\varphi(\tPsi^a \times [0,1]) = X$ is closed. We claim that
\begin{equation} \label{3.9}
\varphi(\tPsi^a \times \set{0}) \subset C_0, \qquad \varphi(\tPsi^a \times \set{1}) \subset C_1.
\end{equation}
Let $w \in \tPsi^a$. By Lemma \ref{Lemma 3.2} \ref{Lemma 3.2.i} and \eqref{3.6}, $\Phi(w_{t_0}) \le t_0^s \le c/2 = c - \bar{\eps}$, so $h(w_{t_0}) = w_{t_0}$ by Lemma \ref{Lemma 2.3} \ref{Lemma 2.3.i}. Since $t_0^s \le \lambda_1^2 \le \tPsi(w)^2$ by \eqref{3.6} and \eqref{3.1}, $\Pz(w_{t_0}) \ge 0$ by \eqref{3.4}, and hence $g(h(w_{t_0})) = g(w_{t_0}) \ge 0$. On the other hand, $T^s > 2a^2 \ge 2\, \tPsi(w)^2$ by \eqref{3.6}, so $\Phi(w_T) < 0$ and $\Pz(w_T) < 0$ by \eqref{3.4}. Then $h(w_T) = w_T$ by Lemma \ref{Lemma 2.3} \ref{Lemma 2.3.i} again, and $g(w_T) < 0$ since $I_s(w_T) = T^s > 2 \lambda_1^2 > \kappa$. So \eqref{3.9} holds. Let
\[
Q = X \cap C_0 \cap C_1 = \set{u \in X : g(h(u)) = 0}.
\]
Then $Q$ is a closed set in $\A$, and $i(Q) \ge i(\tPsi^a)$ by the piercing property $(i_7)$. This proves \ref{Lemma 3.3.i}.

By \eqref{3.8}, $h(u) \in \Ne$ for all $u \in Q$, so we can define an odd continuous map by
\[
\vartheta : Q \to \M_s, \quad \vartheta(u) = \pi(h(u)).
\]
By \eqref{3.5},
\begin{equation} \label{3.10}
\tPsi(\vartheta(u)) = \sqrt{2\, \Phi(h(u))} \quad \forall u \in Q.
\end{equation}
If $u \in Q \setminus O$, then $u \in \Phi^{c + \eps} \setminus O$ by \eqref{3.7}, so $\Phi(h(u)) \le c - \eps$ by Lemma \ref{Lemma 2.3} \ref{Lemma 2.3.ii}, and hence $\tPsi(\vartheta(u)) \le b$ by \eqref{3.10}. This proves \ref{Lemma 3.3.ii}. If $u \in Q$, then either $\Phi(h(u)) \le c - \eps$, in which case $\vartheta(u) \in \tPsi^b$ as before, or $h(u) \in O$ by Lemma \ref{Lemma 2.3} \ref{Lemma 2.3.ii}, in which case $\vartheta(u) \in \pi(O \setminus \set{0})$ since $h(u) \ne 0$. This proves \ref{Lemma 3.3.iii}.
\end{proof}

We are now ready to prove our main result.

\begin{proof}[Proof of Theorem \ref{Theorem 1.2}]
The compactness of $E_\lambda$ for $\lambda > 0$ was proved in Lemma \ref{Lemma 3.2} \ref{Lemma 3.2.iv}, and $E_\lambda = \emptyset$ for $\lambda \le 0$ since $\tPsi > 0$.

\ref{Theorem 1.2.ii} Let $\lambda_k = \dotsb = \lambda_{k+m-1} = \lambda$ and let $c = \lambda^2/2$. Suppose $i(E_\lambda) \le m - 1$. Then $i(K_c) \le m - 1$ by Lemma \ref{Lemma 3.2} \ref{Lemma 3.2.iv}. If $K_c \ne \emptyset$, then since $K_c$ is a compact set in $\A$, there exists $\delta \in (0,\dist{0}{K_c})$ such that $N := N_\delta(K_c)$ satisfies $i(N) = i(K_c)$ by $(i_4)$, and we let $O = \set{u \in W : \dist{u}{K_c} < \delta}$. If $K_c = \emptyset$, we let $N = O = \emptyset$. Let $\eps$, $a$, $b$, $Q$, and $\vartheta$ be as in Lemma \ref{Lemma 3.3}. Since $a > \lambda = \lambda_{k+m-1}$,
\[
i(Q) \ge i(\tPsi^a) \ge k + m - 1
\]
by Lemma \ref{Lemma 3.3} \ref{Lemma 3.3.i} and \eqref{3.2}. Since $Q \setminus O$ and $Q \cap N$ are closed sets in $\A$ whose union is $Q$,
\[
i(Q) \le i(Q \setminus O) + i(Q \cap N) \le i(\tPsi^b) + m - 1
\]
by $(i_5)$, $(i_2)$, and Lemma \ref{Lemma 3.3} \ref{Lemma 3.3.ii}. So $i(\tPsi^b) \ge k$, and hence $\lambda_k \le b < \lambda$ by \eqref{3.2}, a contradiction. So $i(E_\lambda) \ge m$.

Taking $m = 1$ in \ref{Theorem 1.2.ii} shows that $E_{\lambda_k} \ne \emptyset$ by $(i_1)$, so $\lambda_k$ is a Poho\v{z}aev eigenvalue for each $k \ge 1$.

\ref{Theorem 1.2.i} By \eqref{3.1}, $\lambda_1 = \inf_{\M_s} \tPsi > 0$, and the infimum is attained at each point of $E_{\lambda_1} \ne \emptyset$.

Next we show that $\lambda_k \to \infty$. Suppose that $\lambda_k \nearrow \lambda < \infty$ and let $c = \lambda^2/2$. Let $N$ and $O$ be as in the proof of \ref{Theorem 1.2.ii}. Since $K_c$ is compact, $i(N) = i(K_c) < \infty$. Let $\eps$, $a$, $b$, $Q$, and $\vartheta$ be as in Lemma \ref{Lemma 3.3}. Since $a > \lambda \ge \lambda_k$ for all $k$, $i(Q) \ge i(\tPsi^a) = \infty$ by Lemma \ref{Lemma 3.3} \ref{Lemma 3.3.i} and \eqref{3.2}. As in the proof of \ref{Theorem 1.2.ii},
\[
i(Q) \le i(\tPsi^b) + i(N),
\]
so $i(\tPsi^b) = \infty$. Then $\lambda_k \le b < \lambda$ for all $k$ by \eqref{3.2}, contradicting $\lambda_k \to \lambda$.

\ref{Theorem 1.2.iii} Let $\lambda_k < \lambda < \lambda_{k+1}$. Since
\[
\tPsi^{\lambda_k} \subset \M_s \setminus \tPsi_\lambda \subset \tPsi^\lambda \subset \M_s \setminus \tPsi_{\lambda_{k+1}},
\]
it suffices to show that $i(\tPsi^{\lambda_k}) \ge k$ and $i(\M_s \setminus \tPsi_{\lambda_{k+1}}) \le k$ by $(i_2)$. The second inequality follows from Perera et al.\! \cite[Proposition 3.53]{MR2640827} applied to $\tPsi$, which satisfies the (PS) condition by \cite[Proposition 2.6]{MR5043800}, whose proof does not use $(H_{12})$. To prove the first, let $c = \lambda_k^2/2$. Since $\tPsi^{\lambda_k}$ is a closed set in $\A$, there is a closed neighborhood $N \in \A$ of $\tPsi^{\lambda_k}$ such that $i(N) = i(\tPsi^{\lambda_k})$ by $(i_4)$. Let $O = \set{u \in W \setminus \set{0} : \pi(u) \in \text{int}\, N}$, which is an open subset of $W$ since $\pi$ is continuous. By Lemma \ref{Lemma 3.2} \ref{Lemma 3.2.iv}, $\pi(K_c) = E_{\lambda_k} \subset \tPsi^{\lambda_k} \subset \text{int}\, N$, so $O$ is a neighborhood of $K_c$. Let $\eps$, $a$, $b$, $Q$, and $\vartheta$ be as in Lemma \ref{Lemma 3.3} with $\lambda_k$ in place of $\lambda$. Since $b < \lambda_k$ and $\pi(O) \subset N$,
\[
\vartheta(Q) \subset \tPsi^b \cup \pi(O) \subset N
\]
by Lemma \ref{Lemma 3.3} \ref{Lemma 3.3.iii}. Since $a > \lambda_k$, this together with \eqref{3.2}, Lemma \ref{Lemma 3.3} \ref{Lemma 3.3.i}, and $(i_2)$ gives
\[
k \le i(\tPsi^a) \le i(Q) \le i(N) = i(\tPsi^{\lambda_k}). \qedhere
\]
\end{proof}

\begin{remark}
The proof shows that the levels $\lambda_k^2/2$ are critical levels of the functional $\Phi$ in \eqref{1.4} in the sense that $K_{\lambda_k^2/2} \ne \emptyset$. More generally, for $p > 1$, the functional $I_s - J_s^p/p$ can be used in place of $\Phi$, with the levels $(1 - 1/p)\, \lambda_k^{p/(p-1)}$.
\end{remark}

\def\cprime{$''$}

\end{document}